\documentclass[11pt,a4paper]{article}

\usepackage{amsmath,amssymb,amsthm}
\usepackage{graphicx}
\usepackage{color}
\definecolor{redrec}{RGB}{178,32,45}
\definecolor{bluerec}{RGB}{29,88,170}

\newcommand{\Var}{\operatorname{Var}}
\newcommand{\Ind}{\mathbf{1}}
\newcommand{\ee}{\varepsilon}
\newcommand{\PP}{\mathbb{P}}
\newcommand{\EE}{\mathbb{E}}
\newcommand{\Ree}{\operatorname{Re}}
\newcommand{\Imm}{\operatorname{Im}}
\newcommand{\sgn}{\operatorname{sgn}}
\DeclareMathOperator{\Bernoulli}{Bernoulli}

\newcommand{\TMfig}{%
\begin{center}
\setlength{\tabcolsep}{4pt}
\begin{tabular}{*{8}{c}}
1 & 2 & 3 & 4 & 5 & 6 & 7 & 8 \\[2pt]
\textcolor{redrec}{\rule{11pt}{9pt}} & \textcolor{redrec}{\rule{11pt}{9pt}} & \textcolor{bluerec}{\rule{11pt}{9pt}} & \textcolor{redrec}{\rule{11pt}{9pt}} & \textcolor{bluerec}{\rule{11pt}{9pt}} & \textcolor{bluerec}{\rule{11pt}{9pt}} & \textcolor{redrec}{\rule{11pt}{9pt}} & \textcolor{redrec}{\rule{11pt}{9pt}} \\[7pt]
9 & 10 & 11 & 12 & 13 & 14 & 15 & 16 \\[2pt]
\textcolor{bluerec}{\rule{11pt}{9pt}} & \textcolor{bluerec}{\rule{11pt}{9pt}} & \textcolor{redrec}{\rule{11pt}{9pt}} & \textcolor{bluerec}{\rule{11pt}{9pt}} & \textcolor{redrec}{\rule{11pt}{9pt}} & \textcolor{redrec}{\rule{11pt}{9pt}} & \textcolor{bluerec}{\rule{11pt}{9pt}} & \textcolor{redrec}{\rule{11pt}{9pt}}
\end{tabular}
\end{center}}
\newtheorem{theorem}{Theorem}
\newtheorem{lemma}[theorem]{Lemma}
\newtheorem{corollary}[theorem]{Corollary}
\newtheorem{proposition}[theorem]{Proposition}

\begin{document}

\title{Higher-Order Asymptotics for Thue–Morse Coloured Records in Random Permutations}

\author{Aristides V. Doumas\\
National Technical University of Athens, Greece\\
\texttt{adou@math.ntua.gr}}
\date{}

\maketitle

\begin{abstract}
We study upper records in uniformly random permutations whose
positions are coloured according to the Thue--Morse sequence,
with red and blue corresponding to odd and even binary digit
sums, respectively. Let $R_N$ and $B_N$ denote the numbers of
red and blue records in a uniformly random permutation of
$\{1,\ldots,N\}$. We establish a three-term asymptotic expansion for the probability that red records outnumber blue records:
\[
\mathbb{P}(R_N>B_N)
=
\frac12
+
\frac{C_1-\frac12}{\sqrt{2\pi\log N}}
+
\frac{A}{(\log N)^{3/2}}
+
\mathcal{O}\bigl((\log N)^{-5/2}\bigr),
\]
where $C_1>1$ and $A$ are explicitly expressed in terms of
convergent Dirichlet series associated with the Thue--Morse
sequence. The proof exploits the independence of record
indicators and combines Fourier inversion with a
colour-independent formula for the modulus of the characteristic
function and uniform Gaussian-scale expansions. We also obtain
a two-term asymptotic expansion for the probability of equal
numbers of red and blue records. Although this probability
tends to zero, its leading term is of the same order as the
leading correction to $1/2$, making the contribution of ties
essential to the asymptotic analysis. These results quantify
the influence of the arithmetic structure of the Thue--Morse
sequence on the fine asymptotic behaviour of permutation
records.
\end{abstract}


\medskip

\noindent\textbf{MSC 2020 Mathematics Classification.}
Primary 60C05;
Secondary 11B85, 41A60, 60E10.

\section{Thue–Morse Coloured Records }

Let $\mathfrak S_N$ denote the symmetric group of all
permutations of $\{1,\ldots,N\}$, and let
$\pi=(\pi_1,\ldots,\pi_N)$ be uniformly distributed
over $\mathfrak S_N$.
We will call an index $k$ a \textit{record} if
\begin{equation*}
\pi_k>\max_{j<k}\pi_j , \quad k\ge2,
\end{equation*}
with $k=1$ always considered a \textit{record}. We define the record indicator
\begin{equation}
I_1=1,\qquad I_k:=\Ind\{\pi_k>\max_{j<k}\pi_j\},\quad k\ge2.\label{0}
\end{equation}
For a nonnegative integer $k$ let $s_2(k)$ denote its binary
\emph{Hamming weight}, i.e., the number of ones in its binary expansion.
The \emph{Thue--Morse sequence} in signed form is
\begin{equation}
t_k=(-1)^{s_2(k)},\qquad k\ge0,\label{1}
\end{equation}
see, e.g., \cite{K}. Equivalently,
\begin{equation}
t_0=1,\qquad t_{2k}=t_k,\qquad t_{2k+1}=-t_k,
\quad k\ge0. \label{-1}
\end{equation}
Before sampling a random permutation we colour position $k$ \textcolor{redrec}{\textbf{red}} if $t_k=-1$ and,
\textcolor{bluerec}{\textbf{blue}} if $t_k=1$.
Equivalently $k$ is red, if $s_2(k)$ is odd and, blue if
$s_2(k)$ is even. A record occurring at a red position is called a
\emph{red record}; similarly, a record occurring at a
blue position is called a \emph{blue record}.
For example, \(13=(1101)_2\) yields \(s_2(13)=3\) and \(t_{13}=-1\). Thus, position 13 is red, and any record occurring at this position is a red record. The first sixteen positions are shown below:
\TMfig
\begin{center}
\footnotesize
\textcolor{redrec}{\rule{8pt}{8pt}}\enspace Red: odd Hamming weight
\qquad
\textcolor{bluerec}{\rule{8pt}{8pt}}\enspace Blue: even Hamming weight.
\end{center}
Set
\begin{equation}
\varepsilon_k:=-t_k\overset{(\ref{1})}=(-1)^{s_2(k)-1}.\label{3}
\end{equation}
Let $R_N$ and $B_N$ denote the numbers of red and blue
records respectively. Then,
\begin{equation}
D_N:=R_N-B_N=\sum_{k=1}^N\varepsilon_k I_k
=-\sum_{k=1}^N t_k I_k,
\end{equation}
where we have used relation \eqref{3}. The main task of this paper is to determine the detailed asymptotic behavior of
\begin{equation*}
\mathbb{P}(R_N>B_N), \,\,N \to \infty.
\end{equation*}

\begin{figure}[htbp]
\centering
\includegraphics[width=0.70\linewidth]{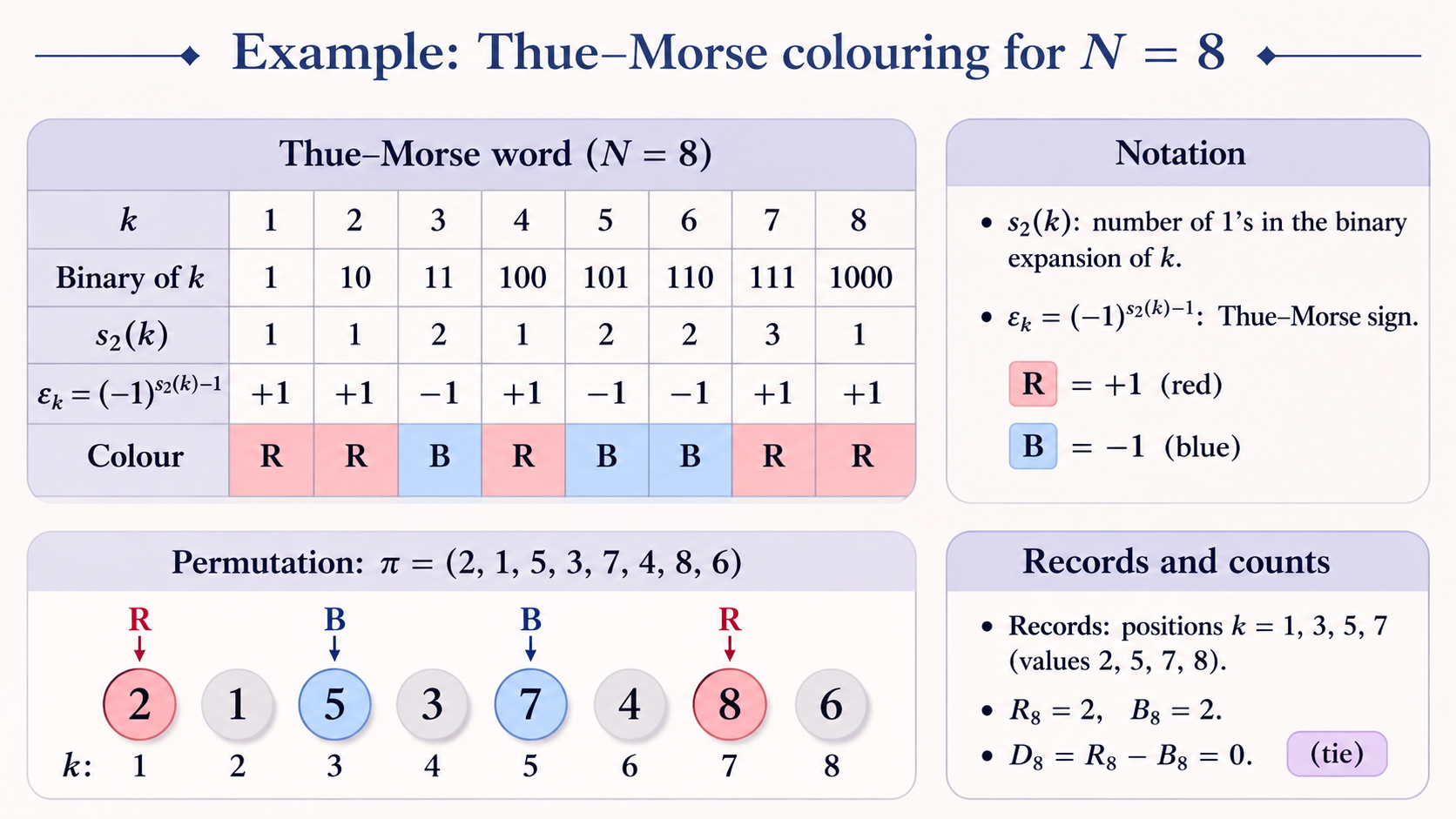}
\caption{Thue--Morse colouring and upper records for $N=8$.}
\label{fig:thue_morse_N8}
\end{figure}

The framework of Dolgopyat–Hafouta~\cite{DH} provides general Edgeworth expansions for sums of independent, bounded, integer-valued random variables. Our contribution is more specific: we derive an explicit three-term asymptotic expansion for the probability associated with Thue–Morse signed records, identifying its coefficients through convergent Dirichlet series. The proof uses direct Fourier analysis, including quantitative control of the tails and lattice effects. Thus, the novelty lies not in a general Edgeworth theorem, but in the explicit higher-order asymptotics for this particular arithmetic model.

\section{The Probabilistic Model and Main Result}
Since $\pi$ is uniformly distributed over
$\mathfrak S_N$, all $N!$ permutations are
equally likely. For each $k=1,\ldots,N$,
we define the relative \textit{rank} of $\pi_k$ by
\[
\rho_k:=1+\#\{j<k:\pi_j>\pi_k\}.
\]
Thus, $\rho_k=j$ if $\pi_k$ is the $j$th
largest element among $\pi_1,\ldots,\pi_k$.
In particular, $\rho_k=1$ if $\pi_k$ is
the largest, and $\rho_k=k$ if $\pi_k$
is the smallest among these elements.
Consequently, the record indicator defined
in \eqref{0} satisfies
\[
I_k=\mathbf{1}_{\{\rho_k=1\}}.
\]
We have the following 
\begin{theorem}
\begin{enumerate}
\item[(i)]
The ranks $\rho_1,\rho_2,\ldots, \rho_N$ are mutually
independent, and
\[
\mathbb{P}(\rho_k=j)=\frac{1}{k},
\qquad j=1,\ldots,k,\quad k=1,\ldots,N.
\]
\item[(ii)]
The record indicators $I_1,I_2,\ldots,I_N$
are mutually independent, and
\begin{equation}
I_k\sim\operatorname{Bernoulli}
\left(\frac{1}{k}\right),
\qquad k=1,\ldots,N.\label{-11}
\end{equation}
\end{enumerate}
\end{theorem}

\textbf{Proof}. This is a classical result (see, e.g.,  \cite{G}, Theorem 17.1). For completeness we give a short proof. The map
\[
\pi\mapsto(\rho_1,\ldots ,\rho_N)
\]
is a bijection from the permutations of
$\{1,\ldots,N\}$ onto
$\prod_{k=1}^N\{1,\ldots,k\}$.
Since $\pi$ is uniformly distributed
the ranks $\rho_k$ are independent and
uniform on $\{1,\ldots,k\}$. As $I_k=\mathbf{1}_{\{\rho_k=1\}}$
the record indicators are independent
with $I_k\sim\operatorname{Bernoulli}(\frac{1}{k})$. \hfill$\blacksquare$\par
For more details on the so-called \textit{Records} we refer the interested reader to A. Rényi's pioneering paper in the area, \cite{R}.\par

\begin{proposition}
Let
\[
q_N(r):=\mathbb{P}(D_N=r), \qquad r\in\mathbb{Z},
\]
with $D_0=0$. Then, conditioning on the last indicator and for $N\geq 1$, we get the recurrence
\[
q_N(r)=\left(1-\frac{1}{N}\right)q_{N-1}(r)
+\frac{1}{N}q_{N-1}(r-\varepsilon_N),
\]
where, $q_0(0)=1$ and $q_0(r)=0$, for $r\neq 0$.

Moreover, if we set $p_N:=\mathbb{P}(D_N>0)$,
we have $p_0=0$ and
\[
p_N-p_{N-1}=
\begin{cases}
\displaystyle\frac{q_{N-1}(0)}{N},
& \varepsilon_N=+1,\\[8pt]
\displaystyle-\frac{q_{N-1}(1)}{N},
& \varepsilon_N=-1.
\end{cases}
\]
\end{proposition}
\textit{Proof.} See, Appendix.  \hfill$\blacksquare$

Although Proposition 2 gives an expression for the probability $\mathbb{P}(D_N>0)$  it gives no insight on 
the behavior of this quantity for large values of $N$. Furthermore, the computational complexity increases with $N$. For this reason, asymptotic estimates of $\mathbb{P}(D_N>0)$ as $N\rightarrow \infty$ are of importance. In this paper we will derive the first three terms in the asymptotic expansion of $\mathbb{P}(D_N>0)$, along with an estimate of the remainder. The outline of the paper follows:\\
In Section~2 we establish the probabilistic framework,
derive a recurrence for the difference
between red and blue record counts (as already seen in Proposition 2), and state
the main asymptotic result. Section~3 is devoted to
the proof starting with a Fourier
inversion formula. Then, we investigate the
cumulants and the characteristic function of the random variable $D_N$
using the cancellation properties of the
Thue--Morse sequence to obtain the required
local expansions and Fourier tail bounds.
A uniform Gaussian-scale expansion subsequently
leads to the main result through the evaluation
of Gaussian integrals. Notice that the resulting three-term expansion (see, Theorem 4) is
determined entirely by the behaviour
of the characteristic function in a
shrinking neighbourhood of the origin. In Section~4 we derive a two-term asymptotic
expansion for the probability of a tie between
red and blue records. In Subsection~4.1 we establish
an exact enumerative identity and derive asymptotic
enumeration results for permutations classified
by the Thue--Morse colours of their upper records.
Finally, the proof of Proposition~2
is given in the Appendix. Before stating our main result we will need the following
\begin{lemma}
Let $\ee_k$ be defined by \eqref{3}, and set
\[
A_N:=\sum_{k=1}^{N}\ee_k.
\]
Then
\begin{equation}
0\le A_N\le 2.
\label{60}
\end{equation}
For $s>0$, consider the Dirichlet series
\begin{equation}
C_s:=\sum_{k=1}^{\infty}\frac{\ee_k}{k^s}.
\label{6}
\end{equation}
This series converges for every $s>0$, and
its partial sums satisfy
\begin{equation}
\sum_{k=1}^{N}\frac{\ee_k}{k^s}
=C_s+\mathcal{O}_s(N^{-s}),
\qquad N\to\infty.
\label{6a}
\end{equation}
Here, the implied constant may depend on $s$,
but is independent of $N$. Moreover,
\begin{equation}
C_1>1.
\label{6b}
\end{equation}
\end{lemma}

\textit{Proof.} Since, $\varepsilon_k=-t_k$ the Thue--Morse recurrence \eqref{-1} yields
\[
\varepsilon_{2k}+\varepsilon_{2k+1}=0,
\qquad k\ge1.
\]
If $N=2m+1$ is odd, then, since
$\varepsilon_1=1$
\[
\begin{aligned}
A_{2m+1}
&=\varepsilon_1+
\sum_{k=1}^{m}
(\varepsilon_{2k}+\varepsilon_{2k+1})=1.\\
\end{aligned}
\]
If $N=2m$ is even, then
\[
\begin{aligned}
A_{2m}
&=\varepsilon_1+
\sum_{k=1}^{m-1}
(\varepsilon_{2k}+\varepsilon_{2k+1})
+\varepsilon_{2m}=1+\varepsilon_m.\\
\end{aligned}
\]
Thus,
\[
A_N=
\begin{cases}
1, & N \text{ odd},\\
1+\varepsilon_{\frac{N}{2}}, & N \text{ even}.
\end{cases}
\]
Since $\varepsilon_k\in\{-1,1\}$ the above proves relation (\ref{60}). For $m>N$ we have
\[
B_m:=\sum_{k=N+1}^{m}\ee_k=A_m-A_N.
\]
Hence, $|B_m|\le 2$. By the celebrated Abel summation formula (see, e.g., \cite{BO}), for $M>N$ and $s>0$,
\[
\begin{aligned}
\sum_{k=N+1}^{M}\frac{\ee_k}{k^s}
&=\frac{B_M}{M^s}+\sum_{k=N+1}^{M-1}B_k
\left(\frac{1}{k^s}
-\frac{1}{(k+1)^s}\right).
\end{aligned}
\]
Since $s>0$, 
\[
\begin{aligned}
\left|\sum_{k=N+1}^{M}\frac{\ee_k}{k^s}\right|
&\le \frac{2}{M^s}
+2\sum_{k=N+1}^{M-1}
\left(\frac{1}{k^s}
-\frac{1}{(k+1)^s}\right)=\frac{2}{(N+1)^s}.\\
\end{aligned}
\]
It follows that the series $C_s$ converges for every $s>0$. Letting $M\to\infty$, we obtain
\[
\left|C_s-\sum_{k=1}^{N}
\frac{\ee_k}{k^s}\right|
\le \frac{2}{(N+1)^s},
\]
which proves \eqref{6a}. Finally,
 \begin{equation}
C_1=\sum_{k=1}^{\infty}\frac{\ee_k}{k}=\sum_{k=1}^{\infty}\frac{\left(-1\right)^{s_{2}(k)-1}}{k}=\int_{0}^{1}\bigg(1-\sum_{k=0}^{\infty}(-1)^{s_{2}(k)}x^{k}\bigg)\frac{dx}{x}=\int_{0}^{1}\frac{1-\phi(x)}{x}dx,
\label{eq:C1integral}
\end{equation}
where, we have used Abel's theorem, and 
 \begin{equation}
\phi(x):=\prod_{j=0}^{\infty}\left(1-x^{2^{j}}\right)=\sum_{k=0}^{\infty}\left(-1\right)^{s_{2}(k)}x^{k},
\label{7}
\end{equation}
(see, e.g., \cite{B} for a proof of (\ref{7})). Of course,
 \begin{equation}
\phi(x)=\left(1-x\right)\phi(x^{2}).
\label{8}
\end{equation}
Notice that the infinite product of (\ref{7}) converges, since, for all $x\in(0,1)$ we have $\sum_{j=1}^{\infty}x^{2^{j}}<\infty$. Now, since $0<\phi(x)<1-x,\, x\in(0,1)$, and by invoking \eqref{eq:C1integral}, it follows that
 \begin{equation}
C_1=\int_0^1\frac{1-\phi(x)}{x}\,dx
>\int_0^1 1\,dx=1.
\label{9}
\end{equation}
\hfill$\blacksquare$\\
We are now ready to present our main result.
\begin{theorem}\textbf{(Main Result)}\label{thm:main}
Let $\pi=(\pi_1,\ldots,\pi_N)$ be a uniformly
random permutation of $\{1,\ldots,N\}$.
Suppose that each position $k$ is coloured red
if $s_2(k)$ is odd, and blue if $s_2(k)$ is even,
where $s_2(k)$ denotes the number of ones in
the binary expansion of $k$. Let $R_N$ and $B_N$ denote the numbers of red
and blue upper records respectively, and, set
$D_N:=R_N-B_N$. Then, for the probability that
the number of red records exceeds the number
of blue records  as $N\to\infty$ we have the following asymptotic expansion
\begin{equation}
\mathbb{P}(D_N>0)
=\frac12+
\frac{C_1-\frac12}{\sqrt{2\pi\log N}}
+\frac{A}{(\log N)^{3/2}}
+\mathcal{O}\bigl((\log N)^{-5/2}\bigr),
\label{eq:main}
\end{equation}
where $C_s$ is the Dirichlet series defined in (\ref{6}), i.e.,
\begin{equation*}
C_s=\sum_{k=1}^{\infty}
\frac{(-1)^{s_2(k)-1}}{k^s}=\sum_{k=1}^{\infty}
\frac{\ee_k}{k^s},
\qquad s>0,
\end{equation*}
with $C_{1}>1$, and,
\begin{equation}
\begin{aligned}
A=\frac{1}{\sqrt{2\pi}}\Bigg(
&\frac{C_2}{2}-\frac{C_3}{3}
-\frac{C_1^3}{6}+\frac{C_1^2}{4}-\frac{C_1}{2}
\left(\gamma-\frac{\pi^2}{6}\right)
-\frac{C_1}{8}
+\frac14\left(\gamma-\frac{\pi^2}{6}\right)
-\frac1{16}
\Bigg),
\end{aligned}
\label{eq:Aexpanded}
\end{equation}
and, $\gamma$ denotes, as usual, the Euler--Mascheroni constant.
\end{theorem}
The expression for $A$ in \eqref{eq:Aexpanded}
can equivalently be written as
\begin{equation}\label{eq:Acompact}
A=\frac1{\sqrt{2\pi}}\left[
-\frac{C_1 -3C_2 +2C_3+C_1^3}{6}-\frac{C_1\left(\gamma-\frac{\pi^2}{6}\right)}{2}
+\frac{C_1}{24}+\frac{\left(\gamma-\frac{\pi^2}{6}\right)+C_1^2}{4}-\frac1{16}\right].
\end{equation}
Numerical approximations
of the constants appearing in
Theorem~\ref{thm:main} are given
in Table~\ref{tab:constants}.

\begin{table}[htbp]
\centering
\caption{Numerical values of the constants
in the main asymptotic expansion.}
\label{tab:constants}
\medskip
\begin{tabular}{cc}
\hline
Constant & Numerical value \\
\hline
$C_1$ & $1.196283264325$ \\
$C_2$ & $1.155255753697$ \\
$C_3$ & $1.094159706022$ \\
$A$   & $0.177541672350$ \\
\hline
\end{tabular}
\end{table}

\section{Asymptotic Analysis}
\subsection{Fourier Inversion}
As we have seen the indicators $I_k$ are independent and $I_k\sim\Bernoulli\left(\frac{1}{k}\right)$. Hence, for the characteristic function of the random variable $D_N =\sum_{k=1}^{N}\ee_{k}I_{k}$ we easily get
\begin{equation}\label{eq:phi}
\phi_N(t):=\EE e^{itD_N}
=\prod_{k=1}^N\left(1+\frac{e^{i\ee_k t}-1}{k}\right).
\end{equation}
The following lemma plays a central role in our analysis.
\begin{lemma}\label{lem:inversion}
Let $D_N$ the random variable of Theorem 4 and its characteristic function of relation \eqref{eq:phi}. Then, for all $N\ge1$ we have
\begin{equation}\label{eq:exact}
\PP(D_N>0)=\frac12+\frac{1}{2\pi}
\int_0^\pi\left[
\Imm\phi_N(t)\cot\frac t2-\Ree\phi_N(t)\right]dt.
\end{equation}
\end{lemma}

\textbf{Proof.} 
Since $D_N$ has finite integer support we have
\[
\Ree\phi_N(t)=\sum_{m\in\mathbb Z}
\PP(D_N=m)\cos(mt).
\]
By the orthogonality of trigonometric functions it follows that, for all integer \(m\),
\[
\int_0^\pi\cos(mt)\,dt=
\begin{cases}
\pi, & m=0,\\
0, & m\neq0.
\end{cases}
\]
Hence, 
\begin{equation}\label{eq:tie}
\PP(D_N=0)=\frac1\pi\int_0^\pi\Ree\phi_N(t)\,dt.
\end{equation}
By the classical Dirichlet-kernel identity
(see, e.g., \cite{S}),
for all positive integers $n$ and $m$, and for
$t\notin2\pi\mathbb Z$ one easily has
\[
\mathcal D_n(t):=\sum_{j=-n}^n e^{ijt}
=1+2\sum_{j=1}^n\cos(jt)
=\frac{\sin\left(\left(n+\frac12\right)t\right)}{\sin(t/2)},
\]
\[
\frac{\mathcal D_m(t)+\mathcal D_{m-1}(t)}2
=\sin(mt)\cot\frac t2.
\]
Hence,
\[
\sin(mt)\cot\frac t2
=1+2\sum_{j=1}^{m-1}\cos(jt)+\cos(mt).
\]
Integrating the above over $[0,\pi]$ we obtain $\pi$
for $m\ge1$, while the integral equals
$0$ for $m=0$, and, $-\pi$ for $m<0$.
Therefore,
\begin{equation}\label{eq:sign}
\sgn(m):=\frac1\pi\int_0^\pi\sin(mt)\cot\frac t2\,dt
\qquad(m\in\mathbb Z),
\end{equation}
where the sign function is defined as
\[
\sgn(m):=
\begin{cases}
1, & m>0,\\
0, & m=0,\\
-1, & m<0.
\end{cases}
\]
Taking expectations in \eqref{eq:sign}, then
using the finite support of $D_N$ to
interchange expectation and integration,
and, using that $\EE[\sin(tD_N)]=\Imm\phi_N(t)$ we obtain
\begin{align}
\EE\left[\sgn(D_N)\right]&=\PP(D_N>0)-\PP(D_N<0) \nonumber\\
&=\frac1\pi\int_0^\pi
\Imm\phi_N(t)\cot\frac t2\,dt.\label{EE1}
\end{align}
Of course,
\begin{align}
2\PP(D_N>0)=1-\PP(D_N=0)+\EE\left[\sgn(D_N)\right].\label{EE2}
\end{align}
By substituting (\ref{EE1}) in (\ref{EE2}) one has the desired result, i.e., relation \eqref{eq:exact} of Lemma 5. For completeness, notice that the apparent
singularity of the integrand (of (\ref{EE1})) at $t=0$
is removable, since $\Imm\phi_N(t)=t\,\EE D_N+\mathcal{O}(t^3),
\,\, t\to0,$ and $\cot(t/2)=2/t+\mathcal{O}(t)$. Finally, let us mention that the term involving $\Ree\phi_N(t)$ in the analysis above
accounts the probability of a tie,
which must be excluded since the
inequality $D_N>0$ is strict. At the end of the paper we present asymptotically the probability of a tie (see, Section 4). \hfill$\blacksquare$

\subsection{Cumulant Expansions and Fourier Tail Estimates}
Recall that the cumulants of a random
variable $X$ with a moment-generating function near zero are defined as follows
\begin{equation}\label{eq:cumdef}
\kappa_r(X):=\left.\frac{d^r}{dt^r}\log\EE(e^{tX})
\right|_{t=0},\qquad r\ge1.
\end{equation}
In particular, $\kappa_1(X)=\EE (X)$ and
$\kappa_2(X)=\Var(X)$. Moreover, cumulants are additive for independent
summands, and $\kappa_r(cX)=c^r\kappa_r(X),\,\,c\in \mathbb{R}$.

\begin{lemma}\label{lem:cumulants}
We have already proved in Lemma 3 that, the series defined in (\ref{6}) converges for all $s>0$. Moreover as $N\to\infty$,
\begin{equation}\label{eq:cumulants}
\begin{aligned}
\kappa_1(D_N)&=C_1+\mathcal{O}\left(\frac{1}{N}\right),\\
\kappa_2(D_N)&=\log N+\gamma-\frac{\pi^{2}}{6}+\mathcal{O}\left(\frac{1}{N}\right),\\
\kappa_3(D_N)&=C_1 -3C_2 +2C_3+\mathcal{O}\left(\frac{1}{N}\right),\\
\kappa_4(D_N)&=\log N+\mathcal{O}\left(1\right).
\end{aligned}
\end{equation}
\end{lemma}
\textbf{Proof.} For a Bernoulli variable with parameter $p$, its first four
cumulants are easily derived as:
\[
p,\quad p-p^2,\quad p-3p^2+2p^3,\quad
p-7p^2+12p^3-6p^4.
\]
Now remember that $D_{N}=\sum_{k=1}^{N}\ee_k I_{k}$, where $I_{k}$ are independent Bernoulli r.v.'s with parameter $p=\frac{1}{k}$. By the properties of the cumulants and the fact that $\ee_k^2 =\ee_k^4=1$ and $\,\ee_k^3 =\ee_k$ one has
\[
\kappa_1(D_N)=\sum_{k=1}^{N}\frac{\ee_k}{k},\qquad
\kappa_2(D_N)=\sum_{k=1}^{N}\left(\frac1k-\frac1{k^2}\right),
\]
\[
\kappa_3(D_N)=\sum_{k=1}^{N}\ee_k
\left(\frac1k-\frac3{k^2}+\frac2{k^3}\right),
\quad
\kappa_4(D_N)=\sum_{k=1}^{N}
\left(\frac1k-\frac7{k^2}+\frac{12}{k^3}-\frac6{k^4}\right).
\]
By applying the celebrated Euler–Maclaurin summation formula (see, e.g., \cite{BO}) i.e.,
\begin{align}
\sum_{k=1}^{N}\frac{1}{k}
&=\ln N+\gamma+\mathcal{O}\left(\frac{1}{N}\right),\\
\sum_{k=1}^{N}\frac{1}{k^{2}}
&=\frac{\pi^{2}}{6}+\mathcal{O}\left(\frac{1}{N}\right),\quad N\rightarrow \infty,
\end{align}
as well as, relation (\ref{6a}) one arrives at \eqref{eq:cumulants}. Interestingly (and this is easy for one to check) the odd order cumulants converge
to finite limits, whereas the even order cumulants grow asymptotically as $\log N$.
 \hfill $\blacksquare$
\\
\\
\noindent\textbf{Remark.}
The asymptotic normality of $D_N$ also follows
from the Lindeberg--Feller central limit
theorem. The centred summands
$\varepsilon_k(I_k-1/k)$ are independent
and uniformly bounded, while, as we proved in the previous Lemma
$\operatorname{Var}(D_N)\sim\log N$.
Thus, the Lindeberg condition yields
\[
\frac{D_N-\mathbb E D_N}
{\sqrt{\operatorname{Var}(D_N)}}
\xrightarrow{d}\mathcal N(0,1).
\]
In particular, $\PP(D_N>0)\to 1/2$.
However, this convergence alone does not
provide the higher-order terms
in our asymptotic expansion, which require the detailed Fourier analysis developed below.\\

For sufficiently small (and fixed) $\delta>0$ the characteristic function
$\phi_N$ admits an analytic logarithm in a complex neighborhood of zero
normalized to vanish at zero. In particular, for $0\le t\le\delta$
we have
\begin{equation}\label{eq:F}
F_N(t)=\log\phi_N(t)=g_N(t)+if_N(t).
\end{equation}
It follows from \eqref{eq:cumdef} that
\begin{equation}\label{eq:Fcumulants}
F_N^{(r)}(0)=i^r\kappa_r(D_N).
\end{equation}
Furthermore, it is an easy exercise for one to see that, $g_N$ is an even function, while $f_N$ is odd.
\begin{lemma}\label{lem:local}
There exists a fixed $\delta>0$ such that, uniformly for real
$0\le t\le\delta$, and as $N\to\infty$
\begin{equation}\label{eq:localg}
g_N(t)=-\frac{\kappa_2(D_N)}2t^2
+\frac{\kappa_4(D_N)}{24}t^4+\mathcal{O}\left(\left(\log N\right)t^6\right),
\end{equation}
\begin{equation}\label{eq:localf}
f_N(t)=\kappa_1(D_N)t
-\frac{\kappa_3(D_N)}6t^3+\mathcal{O}(t^5).
\end{equation}
\end{lemma}
\textbf{Proof.} Set
\begin{equation}\label{hq}
h_k(z):=\log\left(1+\frac{e^{i\ee_k z}-1}{k}\right)\,\,\,\text{and}\,\,\,q_{k}(z):=h_k(z)-\frac{e^{i\ee_kz}-1}{k}.
\end{equation}
Let $w \in \mathbb{C}$. We have
\begin{align}
\left|e^{w}-1\right|&\leq \sum_{n=1}^{\infty}\frac{\left|w\right|^{n}}{n!}= \left|w\right| \sum_{n=0}^{\infty}\frac{\left|w\right|^{n}}{\left(n+1\right)!}\nonumber \\
&\leq \left|w\right| \sum_{n=0}^{\infty}\frac{\left|w\right|^{n}}{n!}=\left|w\right|e^{\left|w\right|}.\label{metro}
\end{align}
Let us choose $\delta>0$, such that 
\begin{align}\label{delta}
2\delta e^{2\delta}<1/2.
\end{align}
For all $|z|\le2\delta$ and in view of (\ref{metro}) we have
\begin{align*}
\left|\frac{e^{i\ee_kz}-1}{k}\right|\leq \frac{1}{2k}.
\end{align*}
Using the above and relation \eqref{hq}
we obtain, for all $k\geq 1$
\begin{align*}
\left|q_{k}(z)\right|&=\left|\sum_{m=2}^{\infty}\frac{\left(-1\right)^{m+1}}{m}\bigg(\frac{e^{i\ee_kz}-1}{k}\bigg)^{m}\right|\\
&\leq \frac{1}{2} \sum_{m=2}^{\infty}\bigg|\frac{e^{i\ee_kz}-1}{k}\bigg|^{m}\le\frac{C}{k^2},
\end{align*}
where the constant $C$ is independent of $k,z,N$. Next, we apply Cauchy's derivative estimate
on the disks $|z-t|\le\delta$, $|t|\le\delta$. 
For each fixed positive integer $r$, we obtain
\begin{align*}
\left|q_{k}^{(r)}(t)\right|\leq \left(\frac{C r!}{\delta^{r}}\right)\frac{1}{k^{2}}=\frac{C_{r}}{k^2},
\end{align*}
where, the constant $C_{r}$ depends on $r$ and is independent of $k,t,N$. It follows that
\begin{align*}
\sum_{k=1}^{N}\left|q_{k}^{(r)}(t)\right|\leq C_{r}\sum_{k=1}^{N}\frac{1}{k^{2}}=\mathcal{O}_{r} \left(1\right),\,\,\,N\rightarrow \infty.
\end{align*}
Thus,
\begin{equation}\label{eq:deriv}
F_N^{(r)}(t)=\sum_{k\le N}
\frac{(i\ee_k)^r e^{i\ee_k t}}k+O_r(1),
\end{equation}
uniformly for $|t|\le\delta$ as $N\to\infty$. The difference between the bounds for
the even and odd derivatives follows
from the Thue--Morse cancellation.
Indeed, by Lemma~3,
\[
\sum_{k=1}^{N}\frac{\varepsilon_k}{k}
=\mathcal{O}(1),
\]
whereas
\[
\sum_{k=1}^{N}\frac{1}{k}
=\mathcal{O}(\log N).
\]
Since $\varepsilon_k^2=1$, it follows from
\eqref{eq:F} and \eqref{eq:deriv} that
\[
g_N^{(6)}(t)=-\cos t\sum_{k=1}^{N}\frac{1}{k}+\mathcal{O}\left(1\right)=\mathcal {O}\left(\log N\right),
\]
\[
f_N^{(5)}(t)=\cos t \sum_{k=1}^{N}\frac{\ee_k}{k}+\mathcal{O}\left(1\right)=\mathcal{O}\left(1\right),\,\,N\to\infty,
\]
where we have used that,  by Lemma 3, we have $\sum_{k=1}^{N}\frac{\ee_k}{k}=\mathcal {O}(1)$. As noted the function $g_N$ (of relation \eqref{eq:F}) is even. Hence, all the odd order derivatives vanish at zero. Similarly, the function $f_N$ is odd. It follows that all the even order derivatives vanish at zero, as well. By invoking  Taylor's theorem and \eqref{eq:cumdef} one completes the proof. 
\hfill $\blacksquare$

Next, we present an identity that is useful for our analysis.
Unlike the phase $f_N$, the modulus of $\phi_N$
does not depend on the signs $\ee_k$.
\begin{proposition}\label{lem:modulus}
Let $t\in \mathbb{R}$, $\phi_N(t)$ the characteristic function of the random variable $D_N$, and $g_{N}(t)$ the real part of the function $F_{N}(t)$ (of relation \eqref{eq:F}).  We have
\begin{equation}\label{eq:modexact}
|\phi_N(t)|^2=\prod_{k=1}^N
\left[1-\frac{2(k-1)}{k^2}(1-\cos t)\right].
\end{equation}
In particular, for $0\leq t\le\delta$ (where $\delta$ is the fixed constant chosen in Lemma 7):
\begin{equation}\label{eq:gexact}
g_N(t)=\frac12\sum_{k=1}^N
\log\left[1-\frac{2(k-1)}{k^2}(1-\cos t)\right].
\end{equation}
Finally, for sufficiently large $N$,
\begin{equation}\label{eq:global}
|\phi_N(t)|\le e^{-\left(\log N\right)t^2/\pi^2},
\qquad 0\le t\le\pi.
\end{equation}
\end{proposition}

\textbf{Proof.} Since, $\ee_k\in\{-1,1\}$, $\cos (\ee_k t)=\cos t$, and $ \sin(\ee_k t)=\ee_k \sin t$. It follows that
\[
\left|1+\frac{e^{i\ee_k t}-1}{k}\right|^2
=1-\frac{2(k-1)}{k^2}(1-\cos t).
\]
Now relation \eqref{eq:phi} yields \eqref{eq:modexact}. By taking logarithms and since $g_{N}(t)=\log \left|\phi_{N}(t)\right|=\frac{1}{2}\log \left|\phi_{N}(t)\right|^{2}$ we get relation \eqref{eq:gexact}. It remains to prove \eqref{eq:global}. Since, $\log x\le x-1$ for $x>0$, we have
\[
|\phi_N(t)|\le\exp\left[-(1-\cos t)
\sum_{k=1}^N\frac{k-1}{k^2}\right].
\]
The sum above is actually the quantity $\kappa_2(D_N)$ of Lemma 6. For sufficiently large $N$ we have $\kappa_2(D_N)\overset{\scriptscriptstyle\text{Lemma~\ref{lem:cumulants}}}{=}\log N+\gamma-\frac{\pi^2}{6}+O(N^{-1})\ge \frac{\log N}{2}$. By applying Jordan’s inequality we have
$1-\cos t= 2\sin^{2}\frac{t}{2} \ge \frac{2t^2}{\pi^2}$, $0\le t\le\pi$. The result now follows immediately.
\hfill $\blacksquare$

\begin{lemma}\label{lem:cutoff}
Set
\begin{equation}\label{eq:cutoff}
t_L:=4\pi\sqrt{\frac{\log\left(\log N\right)}{\log N}},\qquad
\end{equation}
Then, as $N\to\infty$ we have $t_L\to0$, and 
\begin{equation}\label{eq:tails}
\int_{t_L}^\pi\left[
\Imm\phi_N(t)\cot\frac t2-\Ree\phi_N(t)
\right]dt=O\Bigg(\frac{ \log \left(\log N\right)}{\left(\log N\right)^{16}}\Bigg).
\end{equation}
\end{lemma}
\textbf{Proof.} Clearly,  $t_L \xrightarrow{N} 0$. For $N$ sufficiently large we have $0<t_L<\min(\delta,\pi)$, where $\delta$ is the fixed constant defined in (\ref{delta}) . In view of relation \eqref{eq:global} we get
\[
\left|\phi_N(t)\right|\le e^{-\frac{\left(\log N\right) t_L^2}{\pi^2}}=\left(\log N\right)^{-16}.
\]
Now, $\int_{t_L}^\pi\cot(\frac{t}{2})\,dt
=-2\log\sin(\frac{t_L}{2})=\mathcal{O}(\log L)$, where we have used relation \eqref{eq:cutoff}. Hence,
\begin{align*}
\left|\int_{t_L}^\pi\left[
\Imm\phi_N(t)\cot\frac t2-\Ree\phi_N(t)
\right]dt\right|&\leq \left(\log N\right)^{-16} \int_{t_L}^\pi \left[\pi-t_L +\cot\left(\frac{t}{2}\right)\right]dt\\
&=O\Bigg(\frac{ \log \left(\log N\right)}{\left(\log N\right)^{16}}\Bigg). \tag*{$\blacksquare$}
\end{align*}

\subsection{Gaussian-Scale Asymptotics and Proof of the Main Theorem}
We recall that, for $0\le t\le t_L$,
\[
\Imm\phi_N(t)=e^{g_N(t)}\sin f_N(t),\qquad
\Ree\phi_N(t)=e^{g_N(t)}\cos f_N(t).
\]
For convenience, we set \label{eq:a} \label{eq:H}
\begin{align}
a(u)&:=-\frac{\gamma-\frac{\pi^2}{6}}{2}u^2
+\frac{u^4}{24},
\label{eq:a}\\[6pt]
U_L&:=\sqrt{\log N}t_L
\overset{\eqref{eq:cutoff}}{=}
4\pi\sqrt{\log\left(\log N\right)},
\label{eq:ab}\\[6pt]
H(u):&=
\left[
-C_1\left(\gamma-\frac{\pi^2}{6}\right)-\frac{C_1 -3C_2 +2C_3+C_1^3}{3}
-\frac{C_1}{6}
+\frac{\gamma-\frac{\pi^2}{6}+C_1^2}{2}
\right]u^2
+\left(\frac{C_1}{12}-\frac{1}{24}\right)u^4.
\label{eq:H}
\end{align}
Clearly, $U_L \xrightarrow{N} \infty$. We have the following
\begin{lemma}\label{lem:gaussian}
As $N\to\infty$ the following expansion holds
uniformly for $0< u\le U_L$ 
\begin{equation}\label{eq:integrand}
\begin{aligned}
&e^{g_N\left(\frac{u}{\sqrt{\log N}}\right)}
\left[
\sin f_N\left(\frac{u}{\sqrt{\log N}}\right)
\cot\frac{u}{2\sqrt{\log N}}
-\cos f_N\left(\frac{u}{\sqrt{\log N}}\right)
\right]\\
&\qquad=e^{-u^2/2}\left[
2C_1-1+\frac{H(u)}{\log N}
+O\left(\frac{(1+u)^{12}}{(\log N)^2}\right)
\right].
\end{aligned}
\end{equation}
\end{lemma}

\textbf{Proof.} By substituting $t=u/\sqrt{\log N}$ into the expansions of
Lemma~\ref{lem:local} and applying the asymptotic
estimates in \eqref{eq:cumulants}, we obtain\\
\begin{equation}\label{eq:gscaled}
g_N\left(\frac{u}{\sqrt{ \log N}}\right)=-\frac{u^2}{2}+\frac{a(u)}{\log N}
+\mathcal{O}\left(\frac{(1+u)^6}{\left(\log N\right)^2}\right),
\end{equation}
\begin{equation}\label{eq:fscaled}
f_N\left(\frac{u}{\sqrt {\log N}}\right)=\frac{C_1u}{\sqrt {\log N}}
-\frac{\left(C_1 -3C_2 +2C_3\right)u^3}{6\left(\log N\right)^{3/2}}
+O\left(\frac{u(1+u)^4}{\left(\log N\right)^{5/2}}\right).
\end{equation}
uniformly for $0\le u\le U_L$ as $N\to\infty$.
Since $U_L=4\pi\sqrt{\log\log N}$ we have
\[
\frac{U_L^4}{\log N}
=\mathcal{O}\left(
\frac{(\log\log N)^2}{\log N}
\right)=o(1).
\]
Thus, by the definition of $a(u)$
in (41)
\[
\sup_{0\le u\le U_L}
\frac{|a(u)|}{\log N}=o(1).
\]
Moreover, the remainder in relation \eqref{eq:integrand} satisfies
\[
\sup_{0\le u\le U_L}
\frac{(1+u)^6}{(\log N)^2}
=\mathcal{O}\left(
\frac{(1+U_L)^6}{(\log N)^2}
\right)=o(1).
\]
Thus,
\[
\sup_{0\le u\le U_L}
\left|
g_N\left(\frac{u}{\sqrt{\log N}}\right)
+\frac{u^2}{2}
\right|=o(1).
\]
It follows that the exponential in \eqref{eq:integrand}
can be expanded uniformly on
$0\le u\le U_L$. Hence,
\begin{equation}\label{eq:expansion}
e^{g_N\left(\frac{u}{\sqrt {\log N}}\right)}=e^{-u^2/2}
\left[1+\frac{a(u)}{\log N}
+O\left(\frac{(1+u)^8}{\left(\log N\right)^2}\right)\right].
\end{equation}
Similarly, by using \eqref{eq:fscaled} and Taylor's formula for
sine, cosine and cotangent we get
\begin{equation}\label{eq:sine}
\sin f_N\left(\frac{u}{\sqrt {\log N}}\right)=\frac{C_1u}{\sqrt {\log N}}
-\frac{\left[\left(C_1 -3C_2 +2C_3\right)+C_1^3\right]u^3}{6\left(\log N\right)^{3/2}}
+O\left(\frac{u(1+u)^4}{\left(\log N\right)^{5/2}}\right),
\end{equation}
\begin{equation}\label{eq:cosine}
\cos  f_N\left(\frac{u}{\sqrt {\log N}}\right)=1-\frac{C_1^2u^2}{2\log N}
+O\left(\frac{(1+u)^6}{\left(\log N\right)^2}\right),
\end{equation}
\begin{equation}\label{eq:cotangent}
\cot\frac{u}{2\sqrt {\log N}}=
\frac{2\sqrt {\log N}}{u}-\frac{u}{6\sqrt {\log N}}
+O\left(\frac{u^3}{\left(\log N\right)^{3/2}}\right).
\end{equation}

Let us now justify the uniformity of the
expansion near $u=0$. The expansion of \eqref{eq:sine} holds, clearly, uniformly for $0\le u\le U_L$.
In particular, the remainder contains
a factor of $u$, which compensates for
the $1/u$ term in the cotangent
expansion relation \eqref{eq:cotangent}. Indeed, multiplication of \eqref{eq:sine} and \eqref{eq:cotangent}
gives
\[
\begin{aligned}
&\sin f_N\left(\frac{u}{\sqrt{\log N}}\right)
\cot\left(\frac{u}{2\sqrt{\log N}}\right)\\
&\quad=2C_1
-\frac{1}{\log N}
\left(
\frac{C_1-3C_2+2C_3+C_1^3}{3}
+\frac{C_1}{6}
\right)u^2\\
&\qquad+\mathcal{O}\left(
\frac{(1+u)^6}{(\log N)^2}
\right),
\end{aligned}
\]
uniformly for $0<u\le U_L$.
Combining this with (49), we obtain
\begin{equation}\label{eq:bracket}
\begin{aligned}
&\sin f_N\left(\frac{u}{\sqrt{\log N}}\right)
\cot\left(\frac{u}{2\sqrt{\log N}}\right)
-\cos f_N\left(\frac{u}{\sqrt{\log N}}\right)\\
&\quad=2C_1-1+\frac{b(u)}{\log N}
+\mathcal{O}\left(
\frac{(1+u)^{10}}{(\log N)^2}
\right),
\end{aligned}
\end{equation}
where,
\[
b(u):=\left[-\frac{C_1 -3C_2 +2C_3+C_1^3}{3}
-\frac{C_1}{6}+\frac{C_1^2}{2}\right]u^2.
\]
The apparent singularity at $u=0$ is
removable, and the expansion extends
to this point by continuity, with
the same uniform error bound.
Finally, multiplying \eqref{eq:bracket} by \eqref{eq:expansion} yields the desired result, i.e., relation \eqref{eq:integrand}. Notice the coefficient of $\left(\log N\right)^{-1}$ is
\[
(2C_1-1)a(u)+b(u)=H(u),
\]
that is, as defined in relation \eqref{eq:H} and $a(u)$ is the quantity of relation \eqref{eq:a}.  \hfill $\blacksquare$

We now complete the proof of the main result by splitting the integral
in \eqref{eq:exact} into two parts, over
$[0,t_L]$ and $[t_L,\pi]$.
By Lemma~\ref{lem:cutoff}, the contribution
from the second interval is of order
$\mathcal{O}\left(\frac{\log(\log N)}{(\log N)^{16}}\right)$
and, as we shall see, is negligible at the
required order of accuracy. In the first integral, we make the substitution
$t=u/\sqrt{\log N}$ and apply \eqref{eq:a}
together with Lemma~\ref{lem:gaussian}.
As it turns out, at least the first
three terms of the asymptotic expansion of
$\PP(D_N>0)$ are determined completely by a
shrinking neighborhood of $t=0$. We obtain
\begin{align}
\mathbb P(D_N>0)
&=\frac12+
\frac1{2\pi}\int_0^{t_L}
\left[
\operatorname{Im}\phi_N(t)\cot\frac{t}{2}
-\operatorname{Re}\phi_N(t)
\right]dt\nonumber\\[6pt]
&\,\,\,\,\,\,\,\,\,\,\,\,+
\frac1{2\pi}\int_{t_L}^{\pi}
\left[
\operatorname{Im}\phi_N(t)\cot\frac{t}{2}
-\operatorname{Re}\phi_N(t)
\right]dt\nonumber\\[6pt]
&=\frac12+
\frac1{2\pi}\int_0^{t_L}
\left[
\operatorname{Im}\phi_N(t)\cot\frac{t}{2}
-\operatorname{Re}\phi_N(t)
\right]dt
+\mathcal{O}\left(\frac{\log \left(\log N\right)}{\left(\log N\right)^{16}}\right)
\nonumber\\[6pt]
&=\frac12+\frac1{2\pi\sqrt {\log N}}
\int_0^{U_L}e^{-u^2/2}
\left[2C_1-1+\frac{H(u)}{\log N}\right]du
+ \mathcal{O}\left((\log N)^{-5/2}\right),
\label{eq:singleint}
\end{align}
where, the quantity $H(u)$ has been defined in relation \eqref{eq:H}. Notice, also, that in the last equality of \eqref{eq:singleint} we have used that, for any fixed
integer $d\ge0$,
\begin{equation}\label{eq:onebound}
\frac1{\sqrt {\log N}}\int_0^{U_L}e^{-u^2/2}
\mathcal{O}\left(\frac{(1+u)^d}{\left(\log N\right)^2}\right)du
= \mathcal{O}\left((\log N)^{-5/2}\right),\qquad N\to\infty.
\end{equation}
Now, for every fixed polynomial $P(u)$ it is very easy to check that the Gaussian tail satisfies
\[
\int_{U_L}^{\infty} e^{-u^2/2}P(u)\,du
= \mathcal{O}\left((\log N)^{-10}\right),
\qquad N\to\infty.
\]
(We remind the reader that, $U_L=4\pi \sqrt{\log \left(\log N\right)}$).
Thus, we may extend the upper limit of integration in \eqref{eq:singleint} to infinity, preserving the error $ \mathcal{O}\left((\log N)^{-5/2}\right)$.
Using the definition and the properties of the Gamma function one immediately has
\begin{equation}\label{eq:moments}
\int_0^\infty e^{-u^2/2}\,du=\sqrt{\frac\pi2},\quad
\int_0^\infty u^2e^{-u^2/2}\,du=\sqrt{\frac\pi2},\quad
\int_0^\infty u^4e^{-u^2/2}\,du=3\sqrt{\frac\pi2},
\end{equation}

Substituting the Gaussian moments from
\eqref{eq:moments} into \eqref{eq:singleint},
after replacing the upper limit of integration
with infinity, and simplifying, we get after straightforward calculations
\begin{equation}\label{eq:almost}
\begin{aligned}
\PP(D_N>0)=\frac12
+\frac{C_1-\frac12}{\sqrt{2\pi \log N}}
+\frac{M}{2\sqrt{2\pi}\,\left(\log N\right)^{3/2}}
+ \mathcal{O}\left((\log N)^{-5/2}\right),
\end{aligned}
\end{equation}
where,
\[
\frac{M}{2}=
-\frac{C_1 -3C_2 +2C_3+C_1^3}{6}-\frac{C_1 \left(\gamma-\frac{\pi^2}{6}\right)}{2}
+\frac{C_1}{24}+\frac{\left(\gamma-\frac{\pi^2}{6}\right)+C_1^2}{4}-\frac1{16}.
\]
Hence, for the constant $A$ of relation \eqref{eq:main} we have $A=\frac{M}{2\sqrt{2\pi}}$ which agrees with the expression in
\eqref{eq:Acompact}. This completes the proof.
\hfill$\blacksquare$

\section{Asymptotic Probability of Ties}

As a consequence of the preceding analysis
one may also obtain an asymptotic expansion for
the probability of a tie, corresponding to
the event
\[
\{R_N=B_N\}=\{D_N=0\}.
\]

Following the approach used in the proof of
Theorem~\ref{thm:main}, we begin with the
Fourier representation \eqref{eq:tie},
\[
\PP(D_N=0)
=\frac{1}{\pi}\int_0^\pi
\Ree\phi_N(t)\,dt.
\]
Using the expansions of $g_N$ and $f_N$
from Lemma~\ref{lem:local} we substitute
$t=u/\sqrt{\log N}$. The contribution from
the Fourier tail is negligible by  Lemma~\ref{lem:cutoff}, 
and the Gaussian tail estimate allows us
to extend the upper limit of integration
to infinity. We have the following
\begin{corollary}\label{cor:tie}
The probability of a tie
between red and blue records admits the
asymptotic expansion as $N\to\infty$
\begin{equation}\label{eq:stie}
\begin{aligned}
\PP(R_N=B_N)
={}&\frac{1}{\sqrt{2\pi\log N}}\\
&+\frac{1}{\sqrt{2\pi}(\log N)^{3/2}}
\left(
\frac18-\frac{\gamma-\frac{\pi^2}{6}+C_1^2}{2}
\right)\\
&+\mathcal{O}\left((\log N)^{-5/2}\right),
\end{aligned}
\end{equation}
where $C_1$ as defined in relation (\ref{6}). In particular,
\[
\PP(R_N=B_N)
\sim\frac{1}{\sqrt{2\pi\log N}},
\qquad N\to\infty.
\]
\end{corollary}
Thus, even though the probability of a tie
vanishes as $N\to\infty$ it is of the same
asymptotic order as the leading correction
to $\frac{1}{2}$ in Theorem~\ref{thm:main}, and hence cannot
be ignored.

\subsection{Asymptotic Enumeration of Permutations}

The preceding results also yield an asymptotic
enumeration of permutations classified by the
Thue--Morse colours of their upper records.

For a permutation $\pi\in\mathfrak S_N$, let
$R_N(\pi)$ and $B_N(\pi)$ denote its numbers
of red and blue upper records, respectively.
Define
\[
\begin{aligned}
\mathcal R_N
&=\{\pi\in\mathfrak S_N:
       R_N(\pi)>B_N(\pi)\},\\
\mathcal B_N
&=\{\pi\in\mathfrak S_N:
       B_N(\pi)>R_N(\pi)\},\\
\mathcal T_N
&=\{\pi\in\mathfrak S_N:
       R_N(\pi)=B_N(\pi)\}.
\end{aligned}
\]

\begin{proposition}
The Laurent polynomial enumerating permutations
by their red--blue record difference
\[
G_N(z):=
\sum_{\pi\in\mathfrak S_N}
z^{R_N(\pi)-B_N(\pi)},
\]
satisfies the identity
\[
G_N(z)=\prod_{k=1}^{N}(k-1+z^{\varepsilon_k}).
\]
\end{proposition}

\textbf{Proof.} By the bijection between permutations and
their sequences of relative ranks, each
position $k$ admits exactly one rank
corresponding to a new upper record and
$k-1$ ranks corresponding to a non-record.
The former contributes $z^{\varepsilon_k}$
and the latter contributes $1$.
Multiplication over all positions gives
the stated identity. \hfill $\blacksquare$

\begin{corollary}
Let
\[
T:=\frac{1}{\sqrt{2\pi}}
\left(
\frac18-
\frac{\gamma-\frac{\pi^2}{6}+C_1^2}{2}
\right).
\]
Then as $N\to\infty$
\[
\begin{aligned}
|\mathcal R_N|-|\mathcal B_N|
={}&N!\left[
\frac{2C_1}{\sqrt{2\pi\log N}}
+\frac{2A+T}{(\log N)^{3/2}}+\mathcal{O}\Bigg((\log N)^{-5/2}\Bigg)
\right].
\end{aligned}
\]
In particular,
\[
|\mathcal R_N|-|\mathcal B_N|
\sim
\sqrt{\frac2\pi}\,
C_1\frac{N!}{\sqrt{\log N}}.
\]
\end{corollary}

\textbf{Proof.} Since all $N!$ permutations are equally
likely,
\[
\frac{|\mathcal R_N|-|\mathcal B_N|}{N!}
=
2\mathbb P(D_N>0)
+\mathbb P(D_N=0)-1.
\]
The asserted expansion follows directly
from Theorem~4 and Corollary~11. \hfill$\blacksquare$

\section{Appendix}
\textit{Proof of Proposition 2.} Since,
\[
D_N=D_{N-1}+\varepsilon_N I_N
\]
and $I_N$ is independent of $D_{N-1}$,
conditioning on $I_N$ yields
\[
\begin{aligned}
q_N(r)
&=\mathbb{P}(D_N=r)\\
&=\mathbb{P}(D_{N-1}=r,I_N=0)\\
&\quad+
\mathbb{P}(D_{N-1}=r-\varepsilon_N,I_N=1)\\
&=\left(1-\frac{1}{N}\right)q_{N-1}(r)
+\frac{1}{N}q_{N-1}(r-\varepsilon_N).
\end{aligned}
\]
This proves the first assertion. To obtain the recurrence for $p_N$ we have to consider two cases. If $\varepsilon_N=+1$, then
\[
\begin{aligned}
p_N
&=\mathbb{P}(D_N>0)\\
&=\left(1-\frac{1}{N}\right)
\mathbb{P}(D_{N-1}>0)\\
&\quad+\frac{1}{N}
\mathbb{P}(D_{N-1}+1>0)\\
&=p_{N-1}+\frac{1}{N}q_{N-1}(0).
\end{aligned}
\]

If $\varepsilon_N=-1$, then
\[
\begin{aligned}
p_N
&=\left(1-\frac{1}{N}\right)
\mathbb{P}(D_{N-1}>0)\\
&\quad+\frac{1}{N}
\mathbb{P}(D_{N-1}-1>0)\\
&=p_{N-1}-\frac{1}{N}q_{N-1}(1).
\end{aligned}
\]
This completes the proof.  \hfill$\blacksquare$

\end{document}